\documentclass[11pt,a4paper]{article}
\usepackage[T1]{fontenc}
\usepackage{lmodern,amsmath,amssymb,amsthm,tikz-cd,microtype}
\usepackage{xcolor}
\usepackage{hyperref}
\definecolor{linkblue}{RGB}{0,0,160}
\hypersetup{
    colorlinks=true,
    linkcolor=linkblue,
    citecolor=linkblue,
    urlcolor=linkblue
}
\usepackage[left=77.76bp,right=77.76bp,top=79bp,bottom=71bp]{geometry}
\newcommand{\Coarse}{\ensuremath{\mathsf{Coarse}}}
\newcommand{\pc}{\pi_0^{\mathrm{coarse}}}
\newcommand{\EX}{\mathcal E_X}\newcommand{\EY}{\mathcal E_Y}\newcommand{\Emin}{\mathcal E_{\min}}
\newcounter{statement}[section]
\renewcommand{\thestatement}{\thesection.\arabic{statement}}

\newcommand{\thm}[3]{\par\addvspace{7bp}\refstepcounter{statement}\label{#2}\noindent\textbf{#1~\thestatement#3.}\ }
\numberwithin{equation}{section}
\newcommand{\proofhead}{\par\addvspace{7bp}\noindent\textit{Proof.}\ }
\makeatletter
\renewcommand{\section}{\@startsection{section}{1}{\z@}{9bp}{4bp}{\normalfont\large\bfseries}}
\renewcommand{\subsection}{\@startsection{subsection}{2}{\z@}{9bp}{4bp}{\normalfont\large\bfseries}}
\makeatother
\newenvironment{aistatement}{\begin{quote}\small
  \noindent\textbf{Use of Artificial Intelligence}\par\smallskip
  \noindent\ignorespaces
}{\par\end{quote}\ignorespacesafterend
}

\newcommand{\authoraffiliation}{}
\newcommand{\authoremail}{}
\newcommand{\affiliation}[1]{\renewcommand{\authoraffiliation}{#1}}
\newcommand{\email}[1]{\renewcommand{\authoremail}{#1}}
\newcommand{\authorcontact}{\ifx\authoraffiliation\empty\else
    \\[0.5ex]{\small\authoraffiliation}\fi
  \ifx\authoremail\empty\else
    \\[0.3ex]{\small\href{mailto:\authoremail}{\textcolor{black}{\expandafter\nolinkurl\expandafter{\authoremail}}}}\fi
}

\ExplSyntaxOn
\NewDocumentEnvironment{acknowledgements}{+b}{\tl_if_blank:nF {#1} {\par\addvspace{9bp}\noindent\textbf{Acknowledgements.}\enspace
    #1\par
  }
}{}
\ExplSyntaxOff

\begin{document}

\title{\bfseries Coarse Actions and Branching Centers}
\affiliation{Instituto de Matemática Pura e Aplicada (IMPA),
Rio de Janeiro, Brazil} \email{oleg.muravev@impa.br}       \author{Oleg Muravev\authorcontact}
\date{December 15, 2026}
\maketitle
\begin{center}\textbf{Abstract}\end{center}

\begin{quote}\small\noindent We study actions of group objects in the category of coarse spaces modulo closeness. Every such action on a bouquet of at least three metric rays is uniformly close to the pullback of a genuine, uniformly bilipschitz action of the group of coarse connected components of the acting object. Coarse conjugacy classes of these actions are classified by conjugacy classes of permutation representations of that component group. The proof constructs a common radial bilipschitz change of coordinates from an invariant envelope of the family of action maps. The classification extends to all coarse spaces coarsely equivalent to such bouquets. Independently, we introduce entourage-valued branching centers for arbitrary coarse spaces. Their transport under families of uniform coarse equivalences yields a bounded-orbit criterion for all coarse actions. On proper geodesic spaces this criterion is characterized by bounded-diameter three-way separators and an associated branching profile. Besides finite-ended spaces, we exhibit Cantor-ended examples; a dual separator-depth profile distinguishes two such Cantor-ended spaces up to coarse equivalence.
\end{quote}

\begin{aistatement}
During the preparation of this manuscript, the author used ChatGPT (OpenAI) as an assistive tool for critical examination of arguments, literature searches, and improvements to the English language, exposition and LaTeX presentation. The author takes full responsibility for the mathematical correctness, originality, and final content of the article.
\end{aistatement}

\section{Introduction and main results}\label{sec:1}

\noindent A group object in the quotient category of coarse spaces modulo closeness is not in general a set-group equipped with a coarse structure. This distinction is useful for actions: the acting object need only satisfy the group axioms up to a single controlled error, uniformly across all parameters. In particular, uniform quasi-actions of set-groups on geodesic metric spaces are obtained by equipping the acting groups with the minimal coarse structure; see \cite[Chapter 6]{LeitnerVigolo2023}. The aim here is to separate two phenomena: rigidity of actions on spaces with a collection of long directions, and bounded-orbit criteria formulated directly in the coarse category.

Our strongest rigidity statement concerns the metric bouquet

\[
T_I=\bigvee_{i\in I}[0,\infty),\qquad |I|\geq3,
\]
with common vertex $o$ and the usual path metric. For a coarse group $\boldsymbol G$ we write $\pc(\boldsymbol G)$ for its ordinary group of coarse connected components, equipped with the minimal coarse structure when regarded as a coarse group. Write $\boldsymbol T_I$ for the coarse space induced by the metric on $T_I$.
\thm{Theorem}{stmt:1.1}{ (Bouquet strictification)} Let $\boldsymbol G$ be any coarse group and let $\boldsymbol\alpha:\boldsymbol G\times\boldsymbol T_I\to\boldsymbol T_I$ be a coarse action, where $|I|\geq3$. There exist a homomorphism
\[
\sigma:\pc(\boldsymbol G)\longrightarrow\operatorname{Sym}(I)
\]
and a bilipschitz homeomorphism $K:T_I\to T_I$ fixing $o$ such that a controlled representative of $\boldsymbol\alpha$ is uniformly close on $G\times T_I$ to the family obtained by pulling back the genuine component-group action
\[
A_g=K^{-1}P_{\sigma(q(g))}K,\qquad P_\tau(i,t)=(\tau(i),t),
\]
where $q:G\to\pc(\boldsymbol G)$ is the component map. In particular, the realizing family factors through $\pc(\boldsymbol G)$.

The conclusion is stronger than the existence of an action on some other quasi-isometric tree: the underlying bouquet is unchanged, and the simultaneous strictification is bilipschitz. No coboundedness, local finiteness or properness assumption is imposed. The geometry is nevertheless special: general trees need not admit this kind of simultaneous realization; compare the results and examples on quasi-actions in \cite{Manning2006,MosherSageevWhyte2003}.

\thm{Theorem}{stmt:1.2}{ (Classification of bouquet actions)} For $|I|\geq 3$, coarse conjugacy classes of coarse actions of $\boldsymbol G$ on $\boldsymbol T_I$ are in natural bijection with
\[
\operatorname{Hom}(\pc(\boldsymbol G),\operatorname{Sym}(I))/\operatorname{Sym}(I),
\]
where $\operatorname{Sym}(I)$ acts on homomorphisms by conjugation.\par\medskip
Coarse conjugacy means that an isomorphism in \Coarse\ intertwines the two action morphisms; equivalently, a single coarse equivalence intertwines all action maps up to one common closeness entourage. On geodesic metric spaces this is precisely uniform quasi-conjugacy. For a set-group with its minimal coarse structure, the theorem gives the analogous classification of uniform quasi-actions. Our proof further gives a quantitative bilipschitz bound on $K$ in terms of the multiplicative quasi-isometry constant of the action. By transport along coarse equivalences, the classification extends to arbitrary coarse spaces coarsely equivalent to $T_I$.

A distinct part of the paper develops a geometric bounded-orbit criterion that applies to arbitrary coarse spaces. Given a parameter $\lambda$ consisting of entourages and a thickening assignment, we define a branching center $C_\lambda(X)$, witnessed by three escaping coarse rays whose large-scale connecting chains pass near one bounded set.

\thm{Theorem}{stmt:1.3}{ (Center transport and bounded orbits)} The centers transport uniformly under families of uniform coarse equivalences. If all $C_\lambda(X)$ are bounded and at least one is nonempty, then every coarse action of every coarse group on $\boldsymbol X$ has a bounded orbit, equivalently a coarse fixed point.

For proper geodesic spaces this criterion has a precise geometric form. Write $S_d(X)$ for the union of all compact sets of diameter at most $d$ whose complement has at least three unbounded connected components.

\thm{Theorem}{stmt:1.4}{ (Separator characterization)} For proper geodesic $X$, all branching centers are bounded if and only if $S_d(X)$ is bounded for every $d\geq0$. At least one branching center is nonempty exactly when a compact three-way separator exists.

We give finite-ended and Cantor-ended examples. The latter are based on a tree of circles with increasing port separation. The separator profile also distinguishes genuinely different coarse equivalence types within the Cantor-ended family (Theorem~\ref{stmt:4.19}).

\noindent\textbf{Relationship with previous work.} Our coarse-group formalism follows \cite{LeitnerVigolo2023}; for other approaches to coarse structures and their categorical aspects, see \cite{BrodskiyDydakMitra2008,BunkeEngel2020,DikranjanZava2017,DydakHoffland2008}. The quasi-action results for trees \cite{Manning2006,MosherSageevWhyte2003} concern different hypotheses or different target trees. The general bijective realization in \cite[Proposition 13.5.3]{LeitnerVigolo2023} allows a change of space and does not assert an exact action by bilipschitz maps on the original space. Theorem~\ref{stmt:5.7} instead uses a single almost invariant radial envelope to obtain simultaneous strictification on the same bouquet. The one-dimensional approximation argument is related to \cite{Sankaran2006}. For coarse fixed-point problems see \cite{Fukaya2011,Manning2006,TesseraWinkel2022}; for ends see \cite{Geoghegan2008,Hartmann2020,Rashed2022}. Our separator-depth profile differs from the separation profile of finite subgraphs \cite{BenjaminiSchrammTimar2012}.

\noindent\textbf{Organization.} Section~\ref{sec:2} sets conventions. Section~\ref{sec:3} develops the center-transport principle and coarse fixed points; Section~\ref{sec:4} interprets it geometrically and constructs examples. Section~\ref{sec:5} proves strictification and classification. The final subsection gives examples showing why the geometry of the branches is essential.

\noindent\textbf{Terminology.} Following Leitner and Vigolo \cite[Chapter 1]{LeitnerVigolo2023}, we use the term set-group for a group in the classical algebraic sense, that is, a group object in the category of sets. This distinguishes set-groups from group objects in \Coarse, which we call coarse groups.

\section{Coarse spaces and actions}\label{sec:2}
We follow \cite[Sections 2.1--2.7, 4.2, 5.1 and 6.1]{LeitnerVigolo2023}, with the metric conventions of \cite{Roe2003}; for background on coarse geometry, see also \cite{Roe1993}.

\thm{Definition}{stmt:2.1}{} A coarse structure $\EX$ on a set $X$ is a family of subsets of $X\times X$ containing the diagonal $\Delta_X$ and closed under taking subsets, finite unions, opposites $E^{\mathrm{op}}=\{(y,x):(x,y)\in E\}$ and relational composition. Its elements are called entourages. A subset $B$ is bounded if $B\times B\in\EX$. For an entourage $E$ and $A\subseteq X$, write $E(A)=\{x:(x,a)\in E\text{ for some }a\in A\}$. Composition is in the order $(x,z)\in E\circ F$ if $(x,y)\in E$ and $(y,z)\in F$ for some $y$.

\thm{Definition}{stmt:2.2}{} A finite-valued metric $d$ induces the metric coarse structure $\mathcal E_d$, generated by $E_R=\{(x,y):d(x,y)\leq R\}$, $R\geq0$. Boundedness then means finite diameter. The minimal coarse structure $\Emin$ on a set $S$ consists of subsets of $\Delta_S$; abbreviate the trivially coarse space $(S,\Emin)$ by $\boldsymbol S_{\min}$. A metric space is proper if closed bounded subsets are compact, and geodesic if any two points are joined by a distance-realizing segment.

\thm{Definition}{stmt:2.3}{} A map $f:X\to Y$ between metric spaces is an $(L,A,R)$-quasi-isometry ($L\geq1$, $A,R\geq0$) if
\[
L^{-1}d_X(x,x')-A\leq d_Y(fx,fx')\leq Ld_X(x,x')+A
\]
for all $x,x'$, and every point of $Y$ lies within distance $R$ of $f(X)$. The inequalities alone define an $(L,A)$-quasi-isometric embedding. A bijection is $L$-bilipschitz if it and its inverse are $L$-Lipschitz.

\thm{Definition}{stmt:2.4}{} A function $f:X\to Y$ is controlled (bornologous) if $(f\times f)(E)\in\EY$ for all $E\in\EX$. Two controlled maps $f,h:X\to Y$ are close, written $f\approx h$, if $\{(f(x),h(x)):x\in X\}\in\EY$. A coarse equivalence is a controlled map with a controlled coarse inverse $v$ such that $vf\approx\mathrm{id}_X$ and $fv\approx\mathrm{id}_Y$. Such maps are automatically coarsely proper (inverse images of bounded sets are bounded). Roe, in contrast, uses the term coarse map for a controlled proper function, rather than a closeness class \cite[Chapter 2]{Roe2003}.

PreCoarse has coarse spaces and controlled maps; the morphisms in \Coarse\ are coarse maps, namely closeness classes of controlled maps. Following \cite[Definition 2.5.3 and Convention 2.5.4]{LeitnerVigolo2023}, write $\boldsymbol X=(X,\EX)$ and $\boldsymbol f=[f]$ for coarse objects and coarse morphisms. We use boldface in categorical formulas and diagrams, including arguments of $\pc$; ordinary letters denote underlying sets, controlled representatives, and metric spaces in geometric estimates. The notation $[f]$ also denotes a coarse morphism. We retain plain geometric notation for centers and metric profiles. Write $\operatorname{Mor}_{\mathrm{Crs}}(\boldsymbol X,\boldsymbol Y)$ for the set of coarse maps and $\operatorname{Aut}_{\mathrm{Crs}}(\boldsymbol X)$ for the group of invertible coarse maps of the coarse space $\boldsymbol X$. The quotient functor sends $f$ to $[f]$. The singleton $\{\mathrm{pt}\}$ is terminal. The product $\boldsymbol X\times\boldsymbol Y$ has
underlying set $X\times Y$ and coarse structure
generated by the entourages
\[
E\otimes F=
\{((x,y),(x',y')):(x,x')\in E,\ (y,y')\in F\},
\]
where $E\in\mathcal E_X$ and $F\in\mathcal E_Y$.

Every quasi-isometry is a coarse equivalence. Conversely, between geodesic metric spaces coarse equivalences are quasi-isometries: subdivision of geodesics gives affine upper estimates for a map and its inverse, and the inverse relations give an affine lower bound and coarse surjectivity (cf. \cite[Remark 2.8]{GuilbaultMoran2023}). Thus $\operatorname{Aut}_{\mathrm{Crs}}(\boldsymbol X)\cong QI(X)$ for geodesic $X$, where $QI(X)$ is the group of self-quasi-isometries modulo bounded distance. Properness is unnecessary.

\thm{Definition}{stmt:2.5}{} Points are coarsely connected, written $x\sim_c y$, if $(x,y)\in E$ for some entourage $E$. The component set is $\pc(\boldsymbol X)=X/{\sim_c}$; $\boldsymbol X$ is coarsely connected if this set is a singleton. Nonempty finite-valued metric spaces are coarsely connected.

\thm{Definition}{stmt:2.6}{} A coarse group is a group object $\boldsymbol G$ in \Coarse, with structure morphisms $[\ast]:\boldsymbol G\times\boldsymbol G\to\boldsymbol G$, $[(-)^{-1}]:\boldsymbol G\to\boldsymbol G$ and $[e]:\{\mathrm{pt}\}\to\boldsymbol G$. Following \cite[Definition 4.2.1]{LeitnerVigolo2023}, fix controlled representatives $\ast$, $(-)^{-1}$ and $e$, writing $g\ast h$ and $g^{-1}$ for their values. These operations satisfy the group laws up to uniform closeness, not necessarily as exact identities. A coarse action is a morphism $\boldsymbol\alpha:\boldsymbol G\times\boldsymbol X\to\boldsymbol X$ satisfying the action and unit identities in \Coarse\ \cite[Definition 6.1.1]{LeitnerVigolo2023}:
\[
\begin{tikzcd}[column sep=large,row sep=large]
\boldsymbol G\times\boldsymbol G\times\boldsymbol X \arrow[r,"\mathrm{id}_{\boldsymbol G}\times\boldsymbol\alpha"]\arrow[d,"{[\ast]\times\mathrm{id}_{\boldsymbol X}}"'] &\boldsymbol G\times\boldsymbol X\arrow[d,"\boldsymbol\alpha"]\\
\boldsymbol G\times\boldsymbol X\arrow[r,"\boldsymbol\alpha"']&\boldsymbol X
\end{tikzcd}
\qquad
\begin{tikzcd}[column sep=large,row sep=large]
\{\mathrm{pt}\}\times\boldsymbol X\arrow[r,"{[e]\times\mathrm{id}_{\boldsymbol X}}"]\arrow[dr,"\cong"']&\boldsymbol G\times\boldsymbol X\arrow[d,"\boldsymbol\alpha"]\\ &\boldsymbol X
\end{tikzcd}
\]
For a controlled representative $\alpha:G\times X\to X$ of $\boldsymbol\alpha=[\alpha]$, write $\alpha_g(x)=\alpha(g,x)$. All group and action defects are controlled on the entire parameter products. For a coarsified set-group (a set-group with controlled group operations), a strict realization means a genuine jointly controlled action representing $\boldsymbol\alpha$.

\thm{Lemma}{stmt:2.8}{} As in \cite[Remark 4.2.3 and Lemma 7.3.1]{LeitnerVigolo2023}, the components of a coarse group $\boldsymbol G$ form a set-group $\pc(\boldsymbol G)$, naturally identified with $\operatorname{Mor}_{\mathrm{Crs}}(\{\mathrm{pt}\},\boldsymbol G)$, since point maps are close exactly when their values lie in the same coarse component. Its operations are induced by $\ast,(-)^{-1},e$. The component map $q:G\to\pc(\boldsymbol G)$ induces a coarse homomorphism $[q]:\boldsymbol G\to(\pc(\boldsymbol G),\Emin)$.

Since $\pc(\boldsymbol G)$ with the minimal coarse structure is the quotient by the identity component \cite[Lemma 7.3.1]{LeitnerVigolo2023}, $q$ induces, for every set-group $K$, a natural bijection (here $\operatorname{Hom}_{\mathrm{Crs}}$ denotes coarse homomorphisms)
\[
\operatorname{Hom}_{\mathrm{Crs}}(\boldsymbol G,(K,\Emin))\cong
\operatorname{Hom}(\pc(\boldsymbol G),K).
\]
\[
\begin{tikzcd}[column sep=large,row sep=large]
\boldsymbol G\arrow[rr,"\boldsymbol f"]\arrow[dr,"{[q]}"']&&(K,\Emin)\\
&(\pc(\boldsymbol G),\Emin)\arrow[ur,dashed,"\overline{\boldsymbol f}"']&
\end{tikzcd}
\]
Indeed, controlled maps to a minimal coarse space are constant on components, and closeness there is equality.

A set-group with its minimal coarse structure is a trivially coarse group. Its coarse actions on geodesic metric spaces correspond to uniform quasi-actions modulo uniform closeness \cite[Chapter 6]{LeitnerVigolo2023}.

\thm{Definition}{stmt:2.11}{} Following \cite[Section 2.7]{LeitnerVigolo2023}, a family $(f_t:X\to Y)$ is equi-controlled if for each $E\in\EX$ one $U_f(E)\in\EY$ contains $(f_t\times f_t)(E)$ for all $t$ (equivalently, the joint map $T\times X\to Y$ is controlled when $T$ carries the minimal coarse structure). It is a family of uniform coarse equivalences if it has equi-controlled coarse inverses $(v_t)$ and common entourages $K_X,K_Y$ such that $(v_tf_t(x),x)\in K_X$ and $(f_tv_t(y),y)\in K_Y$ for all $t,x,y$.

\thm{Lemma}{stmt:2.12}{} For any coarse action, the maps $\alpha_g$ of a controlled representative form a family of uniform coarse equivalences, with uniform coarse inverses $\alpha_{g^{-1}}$ (see the proof of \cite[Proposition 13.4.6]{LeitnerVigolo2023}). Joint control gives equi-control; the group and action diagrams give the common inverse defects. More generally, uniform coarse equivalences between geodesic metric spaces have common quasi-isometry constants: subdividing geodesics gives common affine upper bounds for the maps and their inverses, and the common inverse defects give a common lower bound and coarse-surjectivity radius.

Evaluating the action at the global elements of $\boldsymbol G$, i.e. at $\operatorname{Mor}_{\mathrm{Crs}}(\{\mathrm{pt}\},\boldsymbol G)$, gives the canonical component representation
\begin{equation}
\rho_{\boldsymbol\alpha}:\pc(\boldsymbol G)\longrightarrow\operatorname{Aut}_{\mathrm{Crs}}(\boldsymbol X),\qquad
\rho_{\boldsymbol\alpha}(q(g))=[\alpha_g].\label{eq:2.1}
\end{equation}
Joint control makes $\alpha_g\approx \alpha_h$ whenever $g\sim_c h$, so the representation is well-defined. The action identities make it a group homomorphism. This does not assert factorization of the whole action morphism through $[q]\times\mathrm{id}_{\boldsymbol X}$, the stronger conclusion of Theorem~\ref{stmt:5.7}.

\thm{Definition}{stmt:2.14}{} Following \cite[Definition 6.2.1]{LeitnerVigolo2023}, two coarse actions of the same coarse group $\boldsymbol G$ are coarsely conjugate if they are isomorphic as coarse $\boldsymbol G$-spaces: an isomorphism $\boldsymbol j:\boldsymbol X\to\boldsymbol Y$ in \Coarse\ satisfies $\boldsymbol j\circ\boldsymbol\alpha=\boldsymbol\alpha'\circ(\mathrm{id}_{\boldsymbol G}\times\boldsymbol j)$. Equivalently, a coarse equivalence $J$ intertwines controlled representatives $\alpha,\alpha'$ up to one common closeness entourage on $G\times X$. On geodesic metric spaces this is uniform quasi-conjugacy.

\section{Branching centers and coarse fixed points}\label{sec:3}
\subsection{Entourage-valued centers and transport}\label{sec:3.1}
\thm{Definition}{stmt:3.1}{} For $P\in\EX$, an escaping $P$-ray is a sequence $\gamma:\mathbb N_0\to X$ such that $(\gamma(n),\gamma(n+1))\in P$ for all $n$ and, for every bounded $B\subseteq X$, all sufficiently late terms lie outside $B$. An $E$-chain is a finite sequence whose successive pairs lie in $E$.
\thm{Definition}{stmt:3.2}{ (Entourage-valued branching centers)} Let $D,P\in\EX$ and let $\Theta:\EX\to\EX$ be any assignment. Put $\lambda=(D,P,\Theta)$. The set $C_\lambda(X)$ consists of all points $x\in X$ for which there exist a nonempty subset $S\subseteq X$ and three escaping $P$-rays $\gamma_1,\gamma_2,\gamma_3$ such that
\begin{itemize}\setlength{\itemsep}{0pt}\setlength{\parskip}{0pt}
\item[(C1)] $x\in S$ and $S\times S\subseteq D$;
\item[(C2)] $\gamma_i(0)\in P(S)$ for $i=1,2,3$;
\item[(C3)] for each $E\in\EX$ there exists $N(E)$ such that, for every $i\ne j$ and $n,m\geq N(E)$, each $E$-chain from $\gamma_i(n)$ to $\gamma_j(m)$ meets $\Theta(E)(S)$.
\end{itemize}
We say $X$ satisfies BC if $C_\lambda(X)$ is bounded for every $\lambda$, and NE if $C_{\lambda_0}(X)$ is nonempty for at least one $\lambda_0$. We do not impose any monotonicity on $\Theta$.

The freedom to let $\Theta(E)$ depend on the step entourage is important: under a coarse equivalence, a chain must be pulled back with a step entourage depending on the original one.

\par\medskip

\thm{Theorem}{stmt:3.4}{ (Uniform transport of centers)} If $(f_t:X\to Y)_{t\in T}$ is a family of uniform coarse equivalences, then for every parameter $\lambda$ on $X$ there exists one parameter $\lambda'$ on $Y$, independent of $t$, with
\[
f_t(C_\lambda(X))\subseteq C_{\lambda'}(Y)\qquad(t\in T).
\]
The same parameter $\lambda'$ works simultaneously for every $t$, as expressed by
\[
\begin{tikzcd}[column sep=large,row sep=large]
C_\lambda(X)\arrow[r,"f_t|_{C_\lambda(X)}"]\arrow[d,hook]&C_{\lambda'}(Y)\arrow[d,hook]\\
X\arrow[r,"f_t"']&Y.
\end{tikzcd}
\]
\proofhead Choose common entourage controls $U_f,U_v$, and symmetric closeness entourages $K_X,K_Y$ containing the diagonal. Fix $\lambda=(D,P,\Theta)$; set $D'=U_f(D)$ and $P'=U_f(P)$, enlarging them to symmetric entourages as needed. Suppose $x\in C_\lambda(X)$ is witnessed by $S$ and $\gamma_i$. For each $t$ let $S_t=f_t(S)$ and $\eta_{t,i}=f_t\circ\gamma_i$. The first two center conditions are immediate.

The $\eta_{t,i}$ escape: for a bounded set $B\subseteq Y$, its $v_t$-image is bounded since $v_t$ is controlled; the $K_X$-thickening of that image is bounded. Since $v_tf_t\approx\mathrm{id}_X$, the intersection of $\gamma_i$ with this thickening has only finitely many terms.

Given $E\in\EY$, take a symmetric entourage $R_E$ containing $U_v(E)$ and $K_X$. The $v_t$-image of an $E$-chain from $\eta_{t,i}(n)$ to $\eta_{t,j}(m)$, together with the two attaching steps at its endpoints, is an $R_E$-chain between $\gamma_i(n)$ and $\gamma_j(m)$. For large $n,m$ it meets $\Theta(R_E)(S)$.

If the meeting vertex is an interior vertex $v_t(y_\ell)$, then $y_\ell$ is related to some $f_t(s)$, $s\in S$, by the entourage $K_Y\circ U_f(\Theta(R_E))$. If it is an attached endpoint, the same conclusion applies to the corresponding $y_0$ or $y_k$, now using the endpoint closeness and the same controls. Enlarge these entourages to a symmetric one $\Theta'(E)$ containing all the relevant compositions. This assignment is independent of $t$ and gives the third condition for $S_t$ and $\eta_{t,i}$. Thus $f_t(x)\in C_{(D',P',\Theta')}(Y)$.\qed

\thm{Lemma}{stmt:3.5}{} For $D\geq0$ and $M\geq1$, put
\[
\lambda_{D,M}=(E_D,E_M,\Theta_M),\qquad \Theta_M(E)=E_{M\max\{1,\|E\|_d\}},
\]
where $\|E\|_d=\sup_{(x,y)\in E}d(x,y)$ and $\|\varnothing\|_d=0$. If $f:X\to Y$ is an $(L,A,R)$-quasi-isometry, then
\[
f(C_{\lambda_{D,M}}(X))\subseteq C_{\lambda_{LD+A,M'}}(Y)
\]
for some $M'\geq1$ depending only on $L,A,R,M$, not on $D$.

\proofhead Choose a coarse inverse $v$ with uniform displacement bounds depending only on $L,A,R$ and an affine upper distance bound, also depending only on these constants (choose $v(y)$ with $d(fv(y),y)\leq R+1$ and use the lower inequality for $f$). For an entourage of norm at most $r$, $r\geq1$, the pulled-back chain with its two attached endpoints, as in Theorem~\ref{stmt:3.4}, has steps of size at most $cr$, with $c\geq1$ depending only on $L,A,R$. Its intersection with the $Mcr$-neighborhood of the witness set transports to within $LMcr+A+R+1$ of the image witness set; an attached endpoint satisfies the same bound. The image witness has diameter at most $LD+A$ and the ray steps and initial distances are at most $LM+A$. Taking $M'\geq\max\{1,LM+A,LMc+A+R+1\}$ proves the claim.\qed

\thm{Corollary}{stmt:3.6}{} The properties BC and NE are invariant under isomorphisms in \Coarse.

\proofhead Apply Theorem~\ref{stmt:3.4} to a coarse equivalence and its inverse; coarse equivalences preserve and reflect boundedness.\qed

\subsection{Coarse fixed points}\label{sec:3.2}
\thm{Definition}{stmt:3.7}{ (Coarse fixed point)} A coarse fixed point of $\boldsymbol\alpha:\boldsymbol G\times\boldsymbol X\to\boldsymbol X$ is a morphism $\boldsymbol p:\{\mathrm{pt}\}\to\boldsymbol X$ such that $\boldsymbol\alpha\circ(\mathrm{id}_{\boldsymbol G}\times\boldsymbol p)=\boldsymbol p\circ !_{\boldsymbol G}$ in \Coarse, where $!_{\boldsymbol G}:\boldsymbol G\to\{\mathrm{pt}\}$ is the unique morphism (identifying $\boldsymbol G\times\{\mathrm{pt}\}\cong\boldsymbol G$). This is the categorical fixed-point condition for internal actions \cite{BorceuxJanelidzeKelly2005,MacLaneMoerdijk1992}:
\[
\begin{tikzcd}[column sep=large,row sep=large]
\boldsymbol G\times\{\mathrm{pt}\}\arrow[r,"\mathrm{id}_{\boldsymbol G}\times\boldsymbol p"]\arrow[d,"{!_{\boldsymbol G\times\{\mathrm{pt}\}}}"']&\boldsymbol G\times\boldsymbol X\arrow[d,"\boldsymbol\alpha"]\\
\{\mathrm{pt}\}\arrow[r,"\boldsymbol p"']&\boldsymbol X
\end{tikzcd}
\]
For any controlled representative $\alpha$, the point $[x]$ is fixed exactly when $\{\alpha_g(x):g\in G\}$ is bounded. Indeed, the displayed equation is closeness of the orbit map to the constant $x$; conversely a bounded orbit is close to $x$ by the unit law. The condition is independent of representatives. See \cite[Section 6.4]{LeitnerVigolo2023} for coarse orbits.

\thm{Remark}{stmt:3.12}{} Individual closeness $\alpha_g\approx\mathrm{id}_X$ for every $g\in G$ does not imply a coarse fixed point. Indeed, the translations $\alpha_n(x)=x+n$ of $\mathbb Z$ on $\mathbb R$ are individually close to the identity but have unbounded orbits.

\thm{Theorem}{stmt:3.13}{ (Coarse fixed-point criterion)} If $X$ satisfies BC and NE, every family $(f_t)_{t\in T}$ of uniform self-coarse-equivalences has a point $x_0$ with $\{f_t(x_0):t\in T\}$ bounded. In particular every coarse action of every coarse group on $X$ has a coarse fixed point.

\proofhead Choose $x_0\in C_{\lambda_0}(X)$ by NE; Theorem~\ref{stmt:3.4} puts all its images in one bounded center. For an action, apply Lemma~\ref{stmt:2.12} and Definition~\ref{stmt:3.7}.\qed

Boundedness of an orbit depends only on its coarse component, by joint control; in particular on a coarsely connected space one bounded orbit implies that all orbits are bounded \cite[Section 6.4]{LeitnerVigolo2023}. An action is cobounded if some orbit is coarsely dense, i.e. $X=E(\{\alpha_g(x):g\in G\})$ for some $x$ and entourage $E$ \cite[Definition 6.4.6]{LeitnerVigolo2023}.

\thm{Corollary}{stmt:3.16}{} An unbounded coarse space satisfying BC and NE admits no cobounded coarse action.

\proofhead If $x$ has bounded orbit and $X=E(\{\alpha_g(y):g\in G\})$, then $x\sim_c \alpha_g(y)$ for some $g$; applying $\alpha_{g^{-1}}$ and using the fixed coarse point $[x]$ gives $x\sim_c y$. Hence the orbit of $y$ is bounded, as is its $E$-thickening $X$, a contradiction.\qed

\par\medskip

\section{Separators, ends, and branching profiles}\label{sec:4}
From now on, unless specified otherwise, metric spaces carry their bounded metric coarse structures. Set $E_r=\{(x,y):d(x,y)\leq r\}$. A three-way separator is a nonempty subset $K\subseteq X$ such that $X\setminus K$ has at least three unbounded connected components.

\subsection{The geometric criterion}\label{sec:4.1}
\thm{Lemma}{stmt:4.1}{} Let $X$ be geodesic and let $\lambda=(D,P,\Theta)$ be a center parameter. Choose $d,p,R\geq0$ with $D\subseteq E_d$, $P\subseteq E_p$ and $\Theta(E_1)\subseteq E_R$. If $x\in C_\lambda(X)$ is witnessed by $S$ and three escaping rays, then
\[
K=\{z\in X:d(z,S)\leq R\}
\]
is a closed bounded three-way separator containing $x$, with $\operatorname{diam}K\leq d+2R$. If $X$ is proper, $K$ is compact.

\proofhead The function $z\mapsto d(z,S)$ is continuous, so $K$ is closed. Since $\operatorname{diam}S\leq d$, the set $K$ is bounded and $\operatorname{diam}K\leq d+2R$. Interpolating the escaping $P$-rays by geodesic segments of length at most $p$ gives continuous paths escaping every bounded set. Each sufficiently late tail lies in one unbounded connected component of $X\setminus K$.

If two tails belonged to the same component, local path connectedness of the geodesic space would provide a path joining late points of the two tails inside $X\setminus K$. The compact image of that path can be subdivided into $E_1$-steps with all vertices outside $K$. This contradicts (C3), because $\Theta(E_1)(S)\subseteq K$. Thus the three tails determine three distinct unbounded components. Properness makes $K$ compact.\qed

\thm{Lemma}{stmt:4.2}{} If $X$ is proper and geodesic, for every $d\geq0$ one can choose a single parameter $\lambda_d$ such that every nonempty compact three-way separator $K$ of diameter at most $d$ satisfies $K\subseteq C_{\lambda_d}(X)$.

\proofhead Take $D=E_d$, $P=E_1$ and $\Theta(E)=E_{r_E}$ with $r_E=\max\{1,\|E\|_d\}$, so that the parameter is $\lambda_{d,1}$. For a separator $K$, choose $o\in K$ and distinct unbounded components $U_i$ of $X\setminus K$. To obtain a discrete geodesic ray with tail in each $U_i$, take segments from $o$ to points in $U_i$ escaping to infinity and, by properness, pass diagonally to limits at integer times. Their limits $\gamma_i(k)$ satisfy $d(\gamma_i(k),\gamma_i(l))=|k-l|$. For $k>\max_{z\in K}d(o,z)$ the approximating segments beyond time $k$ avoid $K$, and their time-$k$ points lie in $U_i$; relative closedness gives $\gamma_i(k)\in U_i$. The discrete rays thus obtained suffice.

With $S=K$, (C1)--(C2) hold. An $E$-chain between sufficiently late points in different $U_i$ that misses $E_{r_E}(K)$ would interpolate to a path avoiding $K$, contrary to separation. This proves (C3) uniformly over all such $K$.\qed

For $d\geq0$ define
\[
S_d(X)=\bigcup\{K: K\subseteq X\text{ compact nonempty three-way separator},\ \operatorname{diam}K\leq d\}.
\]

\thm{Theorem}{stmt:4.3}{ (Three-way separator criterion)} Let $X$ be proper and geodesic. Then
\[
X\text{ has BC}\quad\Longleftrightarrow\quad S_d(X)\text{ is bounded for every }d\geq0.
\]
Moreover, $X$ has NE if and only if a compact three-way separator exists.

\proofhead If BC holds, Lemma~\ref{stmt:4.2} places $S_d(X)$ in one bounded center. Conversely, for each $\lambda$, Lemma~\ref{stmt:4.1} places each $x\in C_\lambda(X)$ in a compact three-way separator of diameter at most a constant depending only on $\lambda$. Hence $C_\lambda(X)\subseteq S_{d(\lambda)}(X)$ and is bounded. The two lemmas also give the equivalence for NE.\qed

\thm{Corollary}{stmt:4.5}{} If $X$ is proper and geodesic, the sets $S_d(X)$ are bounded for all $d$, and a compact three-way separator exists, then every coarse action of every coarse group on $X$ has a bounded orbit. If $X$ is unbounded, there is no cobounded coarse action.

\proofhead Combine Theorems~\ref{stmt:3.13} and \ref{stmt:4.3}, and Corollary~\ref{stmt:3.16}.\qed

\subsection{The branching separator profile}\label{sec:4.2}

Unlike the separation profile of finite subgraphs in \cite{BenjaminiSchrammTimar2012}, the branching separator profile measures the diameter of separators of the whole space. For a nonempty proper geodesic space $X$ and a basepoint $o$, define
\[
\beta_{X,o}(R)=\inf\{\operatorname{diam}K: K\text{ a compact nonempty three-way separator},\ K\cap B_R(o)=\varnothing\},
\]
with $\inf\varnothing=+\infty$ and open $B_R$ in the displayed convention. Then $\beta_{X,o}$ is nondecreasing. If $X$ is bounded, there are no three-way separators, and $\beta_{X,o}\equiv+\infty$.

\thm{Proposition}{stmt:4.6}{} For nonempty proper geodesic $X$,
\[
X\text{ has BC}\qquad\Longleftrightarrow\qquad \lim_{R\to\infty}\beta_{X,o}(R)=+\infty.
\]
This condition is independent of $o$ and invariant under coarse equivalences of proper geodesic spaces.

\proofhead By the definition of $\beta$, failure of divergence is equivalent to the existence of uniformly bounded-diameter separators arbitrarily far from $o$, hence to unboundedness of some $S_d(X)$ (allowing an arbitrarily small increase of $d$ when taking infima). Apply Theorem~\ref{stmt:4.3} and Corollary~\ref{stmt:3.6}; basepoint independence follows from the triangle inequality.\qed

The qualitative divergence is coarse invariant, but the precise growth rate of $\beta$ is not asserted to be invariant. A convenient dual profile for quantitative comparison is
\begin{equation}
s_{X,o}(d)=\sup\{\operatorname{dist}(o,K):K\text{ compact three-way separator},\ \operatorname{diam}K\leq d\},\qquad\sup\varnothing=0.\label{eq:4.1}
\end{equation}

\thm{Proposition}{stmt:4.7}{ (Separator-depth comparison)} Let $X,Y$ be nonempty proper geodesic spaces and suppose they are coarsely equivalent. For suitable basepoints $o_X,o_Y$ there is a constant $C\geq1$ such that
\begin{equation}s_{Y,o_Y}(d)\leq C s_{X,o_X}\bigl(C(d+1)\bigr)+C(d+1)\qquad(d\geq0),\label{eq:4.2}\end{equation}
and the corresponding inequality with $X,Y$ interchanged. Changing basepoints changes $s$ by at most an additive constant.

\proofhead Choose a coarse equivalence $f:Y\to X$. As both spaces are geodesic, it is an $(L,A,R)$-quasi-isometry for some $L,A,R$ by the metric specialization following Definition~\ref{stmt:2.4}. Put $o_X=f(o_Y)$. Let $K\subseteq Y$ be a nonempty compact three-way separator of diameter at most $d$. The parameter of Lemma~\ref{stmt:4.2} is precisely $\lambda_{d,1}$ of Lemma~\ref{stmt:3.5}: its ray step entourage is $E_1$ and its thickening for chains of step size $r$ is $E_{\max\{1,r\}}$. Crucially this same parameter works for all such sets $K$.

The quantitative transfer estimate in Lemma~\ref{stmt:3.5}, with $M=1$, gives numbers $D'=Ld+A$ and $M'$ such that
\[
f(K)\subseteq f(C_{\lambda_{d,1}}(Y))\subseteq C_{\lambda_{D',M'}}(X),
\]

where $M'$ depends only on the chosen quasi-isometry constants and is independent of $d$ and $K$.
Pick $y\in K$ minimizing $d_Y(o_Y,y)$, which exists because $K$ is compact. Lemma~\ref{stmt:4.1} associates to $f(y)\in C_{\lambda_{D',M'}}(X)$ a compact three-way separator $K'\subseteq X$ such that
\[
f(y)\in K',\qquad\operatorname{diam}K'\leq D'+2M'=Ld+A+2M'.
\]
In particular, for some $c>0$ depending only on the original quasi-isometry, $\operatorname{diam}K'\leq c(d+1)$. Since $f(y)\in K'$, the triangle inequality and the lower quasi-isometry bound yield
\begin{align*}
\operatorname{dist}(o_X,K')&\geq d_X(o_X,f(y))-\operatorname{diam}K'\\
&\geq L^{-1}d_Y(o_Y,y)-A-(Ld+A+2M')\\
&\geq L^{-1}\operatorname{dist}(o_Y,K)-c(d+1)-A.
\end{align*}
Rearranging shows $\operatorname{dist}(o_Y,K)\leq C\operatorname{dist}(o_X,K')+C(d+1)$. Taking the supremum over all such $K$ proves \eqref{eq:4.2}. Apply the same reasoning to a fixed quasi-inverse to obtain the converse comparison; changing basepoints incurs only an additive error bounded by their distance.\qed

\subsection{Finite ends and illustrative infinite-ended examples}\label{sec:4.3}

\thm{Definition}{stmt:4.9}{} For a nonempty metric space $X$ and $o\in X$, put
\[
\operatorname{Ends}(X)=\varprojlim_{R\to\infty}\pi_0(X\setminus\overline B_R(o)),
\]
with discrete sets of connected components and bonding maps induced by inclusions. Cofinality of the balls among bounded sets gives basepoint independence; bounded components cannot occur in a compatible family. If $X$ is proper, the limit can equally be taken over compact subsets, and for proper geodesic spaces it is the usual Freudenthal end space \cite[Chapter~13]{Geoghegan2008} and \cite[Chapter~I.8]{BridsonHaefliger1999}. Neither properness nor geodesicity is needed for the definition itself.

In a proper geodesic space every unbounded component of the complement of a compact set contains the tail of an escaping ray (as in Lemma~\ref{stmt:4.2}), hence determines at least one end. A sufficiently large compact ball separates any finite set of distinct ends. In particular, if the end space is finite, each unbounded complementary component of a sufficiently large ball contains exactly one end.

\thm{Theorem}{stmt:4.10}{} Let $X$ be a proper geodesic space with $|\operatorname{Ends}(X)|<\infty$. Then $X$ satisfies BC. Moreover, $X$ satisfies NE if and only if it has at least three ends. Consequently, if $3\leq|\operatorname{Ends}(X)|<\infty$, every coarse action of every coarse group on $\boldsymbol X$ has a bounded orbit.

\proofhead Choose a compact ball $B$ whose complementary unbounded components represent the finitely many ends, one end in each component. Suppose that for some $d$ there exist compact three-way separators $K_n$ with $\operatorname{diam}K_n\leq d$ and $\operatorname{dist}(B,K_n)\to\infty$. By geodesicity, each $K_n$ is eventually contained in a single component $U_n$ of $X\setminus B$: otherwise a geodesic between two points of $K_n$ would cross $B$ and exceed the diameter bound. Write $U=U_n$ for a fixed sufficiently large $n$. The ball $B$ is connected, and every component of its complement other than $U$ is joined to it in $X\setminus K_n$. If $U$ is bounded, no unbounded component disjoint from $B$ can be contained in $U$. If $U$ is unbounded, it carries just one end, so there cannot be two unbounded components of $X\setminus K_n$ contained in $U$: each would represent a distinct end of $X$. Thus $X\setminus K_n$ has at most two unbounded components, a contradiction. All $S_d(X)$ are bounded, so BC follows from Theorem~\ref{stmt:4.3}. A compact separator with three unbounded complementary components exists exactly when there are at least three ends, by the end-separation facts above. The last assertion follows from Corollary~\ref{stmt:4.5}.\qed

\noindent In particular, Theorem~\ref{stmt:4.10} recovers the classical fact that an infinite connected locally finite vertex-transitive graph cannot have a finite number of ends greater than two \cite[Theorem 9.2]{Cameron2004} and \cite{Jung1981}: vertex transitivity gives an unbounded orbit.

\thm{Example}{stmt:4.13}{} For any set $I$ with $|I|\geq3$, the bouquet $T_I$ satisfies BC and NE, whether or not $I$ is finite. Indeed, a bounded three-way separator cannot be contained in a single branch away from the common vertex $o$. In Lemma~\ref{stmt:4.1}, if $x$ has radius greater than $d+R$, the witness set $S$ and its closed $R$-neighborhood lie in a single branch away from $o$, so the complement has at most two unbounded components, a contradiction. Thus $C_\lambda(T_I)\subseteq\overline B_{d+R}(o)$ when $D\subseteq E_d$, $\Theta(E_1)\subseteq E_R$. Three distinct rays sampled at integer times witness NE with $S=\{o\}$, $D=E_0$, $P=E_1$ and $\Theta(E)=E_{\max\{1,\|E\|_d\}}$. Also, for every $R>0$ the connected components of $T_I\setminus\overline B_R(o)$ are indexed by $I$ and the bonding maps are identities. Hence $\operatorname{Ends}(T_I)\cong I$ with the discrete topology, without a properness assumption.

\par\medskip

\thm{Remark}{stmt:4.15}{} Topological ends alone do not determine this coarse condition on a nongeodesic metric model. Consider
\[
X=(\mathbb R\times\{0\})\cup(\{0\}\times[0,1])\cup([0,\infty)\times\{1\})
\]
with the ambient Euclidean distance. It has three topological ends, yet is quasi-isometric to $\mathbb R$: the upper ray stays at distance 1 from the lower positive ray. In particular the large-scale three-way separator condition above is not detected by the raw topological end count of this nongeodesic presentation.

\subsection{Cantor ends with prescribed branching scales}\label{sec:4.4}
\thm{Definition}{stmt:4.16}{} Let $1\leq a_0\leq a_1\leq\cdots$ and $a_n\to\infty$. Start with a rooted trivalent tree whose root has three children and whose other vertices have two children. Replace each depth-$n$ vertex by a metric circle of circumference $3a_n$, with three marked ports at pairwise arc distance $a_n$. Replace each tree edge from level $n$ to level $n+1$ by an interval of length $a_n+a_{n+1}$ attached to the corresponding ports. Denote the resulting path-metric graph by $X_a$, and fix a basepoint $o$ on the root circle.

\thm{Lemma}{stmt:4.17}{} Consider a graph made by replacing the vertices of a trivalent tree by circles with three ports and joining the ports by intervals. If a closed metric ball $\overline B_s(x)$ meets at most one port and $s$ is smaller than one quarter of the separation between distinct ports on each circle it meets, then its complement has at most two unbounded connected components.

\proofhead If the ball contains no port, it is contained in one connecting interval or in a port-free portion of a single circle and can at most separate one tree direction from the rest. If it meets one port, the small-radius assumption prevents it from approaching either other port on the same circle or a port at the other end of an attached interval. Outside the ball the two remaining ports remain connected along the complementary circle arc, so again at most one tree direction is separated from the others. Any remaining bounded components are irrelevant to the claim.\qed

\thm{Theorem}{stmt:4.18}{ (Cantor-ended branching spaces)} For every sequence $a=(a_n)$ in Definition~\ref{stmt:4.16}, the graph $X_a$ is proper geodesic, its space of ends is homeomorphic to the Cantor set, and it has BC and NE. More precisely, there are radii $R_n\to\infty$ such that for all sufficiently large $n$,
\begin{equation}
\frac18a_{n+1}\leq\beta_{X_a,o}(R_n)\leq\frac32a_{n+1}.\label{eq:4.3}
\end{equation}

\proofhead Local finiteness and the lower bound $a_n\geq1$ ensure that bounded balls intersect only finitely many circles and connecting intervals, and their intersections there are compact. Thus $X_a$ is proper and geodesic. Contracting each circle to a vertex while retaining the connecting intervals gives the underlying rooted trivalent tree and identifies the components outside successive finite-depth subgraphs; hence the end space is Cantor.

Let $V_n$ be the union of circles at levels at most $n$, and put
\[
T_n=\max_{x\in V_n}d(o,x),\qquad R_n=T_n+\frac14a_{n+1}.
\]
Every depth-$(n+1)$ circle lies outside $B_{R_n}(o)$ for all large $n$. Indeed, the distance from the entrance port of a level-$n$ circle to an entrance port of its child is $2a_n+a_{n+1}$: one traverses an arc of length $a_n$ in the parent circle and an interval of length $a_n+a_{n+1}$. On a depth-$n$ circle, the farthest point is within $\frac32a_n$ of its entrance port. To make the level comparison explicit, let $\delta_1,\delta_2,\delta_3$ denote the distances from the root basepoint to the three root ports. The entrance distance of a vertex circle at depth $n\geq1$ along root branch $j$ is
\[
D_{n,j}=\delta_j+a_0+a_1+\sum_{k=1}^{n-1}(2a_k+a_{k+1}).
\]
This follows by summing the arc-and-interval lengths along the unique path of circles from the root. Since $\max_j\delta_j-\min_j\delta_j\leq\frac32a_0$ and $T_n\leq\max_j D_{n,j}+\frac32a_n$, every entrance port at depth $n+1$ is at distance at least
\[
\min_j D_{n,j}+2a_n+a_{n+1}\geq T_n+a_{n+1}+\frac12a_n-\frac32a_0
\]
from $o$. For all sufficiently large $n$ this exceeds $R_n=T_n+\frac14a_{n+1}$. Therefore every depth-$(n+1)$ circle, and by positivity of all successive lengths every deeper circle, lies outside $B_{R_n}(o)$. A level-$(n+1)$ circle separates its parent direction from two infinite descendant directions, and its diameter is $\frac32a_{n+1}$. This proves the upper bound in \eqref{eq:4.3}.

For the lower bound, suppose $K$ is a compact set disjoint from $B_{R_n}(o)$ with $\operatorname{diam}K<\frac18a_{n+1}$. Choose $x\in K$ and put $s=\frac18a_{n+1}$. The ball $\overline B_s(x)$ cannot reach levels at most $n$: these lie within $T_n$ of $o$, while $d(o,x)\geq T_n+\frac14a_{n+1}$. At deeper levels all distinct ports of a circle are separated by at least $a_{n+1}$, and the intervals joining successive levels are longer still. Thus the ball meets at most one port and satisfies Lemma~\ref{stmt:4.17}. Its complement has at most two unbounded components. If $K$ were a three-way separator, each of the three unbounded complementary components of $X_a\setminus K$ would contain the tail of an escaping geodesic ray, by the argument in Lemma~\ref{stmt:4.2}. These tails eventually avoid the bounded ball and lie in distinct unbounded components of its complement, since the ball contains $K$. Contradiction.

Since $a_{n+1}\to\infty$ and $\beta$ is nondecreasing, the lower bounds on the divergent sequence $R_n$ imply $\beta(R)\to\infty$. Proposition~\ref{stmt:4.6} gives BC. Deleting the root circle separates three infinite descendant directions, giving NE.\qed

The next result illustrates why quantitative separator data, rather than only the Boolean property BC, may be useful in coarse classification.

\thm{Theorem}{stmt:4.19}{ (Distinct coarse equivalence types)} Let $X_{\mathrm{lin}}$ and $X_{\mathrm{exp}}$ be the spaces of Definition~\ref{stmt:4.16} for
\[
a_n=n+1\qquad\text{and}\qquad b_n=2^n,
\]
respectively. Then $X_{\mathrm{lin}}$ and $X_{\mathrm{exp}}$ are not coarsely equivalent (equivalently, not quasi-isometric), although both are proper geodesic, have Cantor end space, and satisfy BC and NE.

\proofhead For $X_{\mathrm{lin}}$, a depth-$n$ circle is a three-way separator of diameter $\frac32(n+1)$ and lies at distance from the root at least
\[
\sum_{k=0}^{n-1}(a_k+a_{k+1})\asymp n^2,
\]
up to the harmless choice of the root basepoint (indeed the true distance also includes travel within the parent circles). Taking $n$ proportional to $d$ gives $c_1>0$ such that
\begin{equation}
s_{X_{\mathrm{lin}},o}(d)\geq c_1d^2\qquad(d\gg1).\label{eq:4.4}
\end{equation}
For $X_{\mathrm{exp}}$, the radii $R_n$ from Theorem~\ref{stmt:4.18} are $O(2^n)$, because distances through a depth-$n$ subgraph are bounded by a geometric sum. Moreover,
\[
\beta_{X_{\mathrm{exp}},o}(R_n)\geq 2^{n+1}/8.
\]

For a large $d$, take the least $n$ with $2^{n+1}/8>d$. Then $R_n=O(d)$ and no three-way separator of diameter at most $d$ can lie outside $B_{R_n}(o)$. Consequently
\begin{equation}
s_{X_{\mathrm{exp}},o}(d)\leq c_2(d+1).\label{eq:4.5}
\end{equation}

If the spaces were coarsely equivalent, Proposition~\ref{stmt:4.7}, applied with $Y=X_{\mathrm{lin}}$ and $X=X_{\mathrm{exp}}$, would turn \eqref{eq:4.5} into $s_{X_{\mathrm{lin}},o}(d)=O(d)$, contradicting \eqref{eq:4.4}.\qed

\par\medskip

\section{Actions on bouquets of rays}\label{sec:5}
This section contains the main rigidity argument. For any set $I$ with $|I|\geq3$, let $T_I$ denote the bouquet of half-lines with vertex $o$. Write $(i,t)$ for the point at radius $t>0$ on the $i$-th branch and $r(x)=d(o,x)$. Then
\begin{equation}
d((i,s),(j,t))=\begin{cases}|s-t|,&i=j,\\s+t,&i\neq j.\end{cases}\label{eq:5.1}
\end{equation}

We use the quasi-isometry conventions of Definition~\ref{stmt:2.3}.

By a uniform quasi-action of a set-group $G$ on $X$ we mean a family of $(L,A,R)$-self-quasi-isometries $\alpha_g:X\to X$, with the same parameters $L,A,R$ for all $g\in G$, and one common constant $\Delta\geq0$ such that
\[
\sup_{x\in X}d(\alpha_e x,x)\leq\Delta,\qquad \sup_{x\in X}d(\alpha_g\alpha_h x,\alpha_{gh}x)\leq\Delta\qquad(g,h\in G).
\]

This is the standard convention in \cite{Manning2006,MosherSageevWhyte2003}. We use the common quasi-isometry constants for the quantitative estimates below.

\subsection{Uniform maps, branch permutations, and radial monotonicity}\label{sec:5.1}

By Lemma~\ref{stmt:2.12}, the action maps on a geodesic metric space have common quasi-isometry constants $L,A,R$. The action and inverse defects give constants $\Delta,K\geq0$ such that
\begin{align}
d(\alpha_g\alpha_hx,\alpha_{g\ast h}x)&\leq\Delta,\label{eq:5.2}\\
\max\{d(\alpha_{g^{-1}}\alpha_gx,x),d(\alpha_g\alpha_{g^{-1}}x,x)\}&\leq K\label{eq:5.3}
\end{align}
for all $g,h,x$.

By Theorem~\ref{stmt:3.13} and the center witness at $o$ in Example~\ref{stmt:4.13}, the common vertex has a uniformly bounded orbit:
\begin{equation}V:=\sup_{g\in G}r(\alpha_go)<\infty.\label{eq:5.4}\end{equation}

\thm{Lemma}{stmt:5.2}{} Every coarse equivalence $f:T_I\to T_J$ between nonempty bouquets induces a bijection of branch sets: for each $i\in I$, the image of the tail of branch $i$ lies in a single branch $\tau_f(i)\in J$. The bijection depends only on the closeness class of $f$ and is compatible with composition. For a family of uniform coarse equivalences between bouquets with at least three branches, there is one threshold $T$ valid for all maps and all input branches. In particular, for the action maps $\alpha_g$ there is one such threshold, and their branch permutations induce a homomorphism
\[
\sigma:\pc(\boldsymbol G)\to\operatorname{Sym}(I).
\]
\proofhead The map and a coarse inverse are quasi-isometries because bouquets are geodesic. For a single map the distance $V_f=d(o_J,f(o_I))$ is finite; for a family with at least three branches, Example~\ref{stmt:4.13} and Theorem~\ref{stmt:3.4} bound these distances uniformly, by transporting the common center witness $o_I$ to a bounded center in $T_J$. The metric specialization of Lemma~\ref{stmt:2.12} gives common quasi-isometry constants $L,A$ for a uniform family. Thus
\[
r_J(f(i,t))\geq L^{-1}t-A-V_f.
\]
Choose $T$ so the right-hand side exceeds $L+A$ for all $t\geq T$ (uniformly in the family when applicable). Images of points on one input branch at input distance at most one cannot then lie in distinct output branches: their output distance would exceed $L+A$. Chaining steps of length at most one proves eventual branch preservation, with a threshold independent of the input branch. Applying the same argument to a coarse inverse gives an inverse assignment, since close maps have identical eventual branch assignments and the radii of images tend to infinity. Compatibility with composition follows from the same escape property. Finally \eqref{eq:2.1} gives the component representation of the action; composing with the branch permutation homomorphism gives $\sigma$.\qed

The following quantitative one-dimensional estimates adapt the usual monotonicity and piecewise-linear approximation arguments for quasi-isometries of the line; compare \cite[arXiv version, Theorem 1.2 and Lemma 2.2]{Sankaran2006}.

\thm{Lemma}{stmt:5.3}{} Suppose $f:[a,\infty)\to[0,\infty)$ is an $(L,A)$-quasi-isometric embedding. Then for all $a\leq s\leq t$,
\[
f(s)\leq f(t)+B(L,A),\qquad B(L,A)=L^2(L+2A)+A.
\]

\proofhead If $f(s)>f(t)$, let $m\geq1$ be the least integer with $f(t+m)>f(s)$; it exists since the lower quasi-isometry inequality implies $f(u)\to\infty$. Then $0<f(t+m)-f(s)\leq L+A$ by the upper bound at a unit step. The lower bound gives $t+m-s\leq L(L+2A)$, hence $f(s)-f(t)\leq L^2(L+2A)+A$.\qed

\thm{Lemma}{stmt:5.4}{} For the action maps, if $T\leq s\leq t$, then
\begin{equation}
(t-s)/L-C\leq r(\alpha_g(i,t))-r(\alpha_g(i,s))\leq L(t-s)+A,\label{eq:5.5}
\end{equation}
where $C=A+2B(L,A)$.
\proofhead On the tail the radial coordinate is a quasi-isometric embedding into a single ray by Lemma~\ref{stmt:5.2}. For a nonnegative increment the lower bound is immediate. Otherwise Lemma~\ref{stmt:5.3} bounds the decrease by $B$, and the lower quasi-isometry inequality gives $(t-s)/L\leq A+B$, yielding the claimed signed bound. The upper bound is immediate.\qed

\thm{Lemma}{stmt:5.5}{} Suppose $u_i:[0,\infty)\to[0,\infty)$ satisfy
\begin{equation}
(t-s)/L-C\leq u_i(t)-u_i(s)\leq L(t-s)+C\quad(0\leq s\leq t),\label{eq:5.6}
\end{equation}
with $0\leq u_i(0)\leq B$, where $L\geq1$, $B,C\geq0$ are independent of $i$. There are increasing $2L$-bilipschitz homeomorphisms $\varphi_i:[0,\infty)\to[0,\infty)$ with $\sup_{i,t}|u_i(t)-\varphi_i(t)|<\infty$.

\proofhead Choose a common mesh $a>0$ with $B+C\leq a/(2L)$. Define $\varphi_i(0)=0$ and $\varphi_i(na)=u_i(na)$ for integers $n\geq1$, and interpolate affinely. By \eqref{eq:5.6}, every mesh increment, including $u_i(a)$ on the first interval, lies between $a/(2L)$ and $2La$. Thus all slopes belong to $[(2L)^{-1},2L]$, giving increasing surjective homeomorphisms with the desired bilipschitz constant. On $[na,(n+1)a]$, $n\geq1$, both $u_i(t)$ and $\varphi_i(t)$ belong to $[u_i(na)-C,u_i(na)+La+C]$, so their distance is at most $La+2C$. On $[0,a]$ both are bounded by $B+La+C$. These estimates are uniform.\qed

\subsection{An invariant radial envelope and strictification}\label{sec:5.2}

The group axioms give one entourage $W\in\mathcal E_G$ containing all pairs $((k\ast h^{-1})\ast h,k)$. For every coarse action, joint control on $W\otimes\Delta_X$ gives a common entourage containing all pairs $(\alpha_{(k\ast h^{-1})\ast h}(x),\alpha_k(x))$. In the metric case, write $D$ for a uniform distance bound:
\begin{equation}
d(\alpha_{(k\ast h^{-1})\ast h}x,\alpha_kx)\leq D.\label{eq:5.6a}
\end{equation}

\thm{Theorem}{stmt:5.7}{ (Simultaneous strictification)} Let $\boldsymbol\alpha:\boldsymbol G\times\boldsymbol T_I\to\boldsymbol T_I$ be a coarse action of an arbitrary coarse group $\boldsymbol G$ with underlying set $G$, where $|I|\geq3$. Choose a controlled representative $\alpha:G\times T_I\to T_I$ of $\boldsymbol\alpha$ and write $\alpha_g(x)=\alpha(g,x)$. Let $q:G\to\pc(\boldsymbol G)$ be the component map. For $\tau\in\operatorname{Sym}(I)$, denote by $P_\tau$ the isometry of $T_I$ given by $P_\tau(o)=o$ and $P_\tau(i,t)=(\tau(i),t)$. For the homomorphism $\sigma:\pc(\boldsymbol G)\to\operatorname{Sym}(I)$ of Lemma~\ref{stmt:5.2}, there is a bilipschitz homeomorphism $K:T_I\to T_I$ fixing $o$ such that
\begin{equation}
\sup_{g\in G,\,x\in T_I}d(\alpha_gx,K^{-1}P_{\sigma(q(g))}Kx)<\infty.\label{eq:5.7}
\end{equation}

Hence, in \Coarse, the action is the pullback along $[q]$ of a genuine component-group action by uniformly bilipschitz homeomorphisms fixing $o$. More precisely, for a common multiplicative quasi-isometry constant $L$ of the action maps, $K$ may be chosen $2L$-bilipschitz and each realizing map $K^{-1}P_{\sigma(h)}K$ is $4L^2$-bilipschitz.

\proofhead Fix a controlled representative $\alpha$, and let $\Delta$ be its uniform action defect. The common bound \eqref{eq:5.4} and the quasi-isometry upper inequality show that
\[
R(x):=\sup_{g\in G}r(\alpha_g x)\qquad\text{satisfies}\qquad 0\leq R(x)\leq Lr(x)+A+V.
\]

For fixed $h\in G$, set
\[
S_h(x)=\sup_{g\in G}r(\alpha_{g\ast h}x).
\]
Clearly $S_h(x)\leq R(x)$. Conversely, given $k$ choose $g=k\ast h^{-1}$; \eqref{eq:5.6a} gives $r(\alpha_kx)\leq r(\alpha_{g\ast h}x)+D$. Taking suprema,
\[
R(x)-D\leq S_h(x)\leq R(x).
\]
The action defect yields $|R(\alpha_hx)-S_h(x)|\leq\Delta$, since the suprema of $r(\alpha_g\alpha_hx)$ and $r(\alpha_{g\ast h}x)$ differ by at most $\Delta$. Hence

\begin{equation}
|R(\alpha_h x)-R(x)|\leq D+\Delta\qquad(h\in G,\ x\in T_I).\label{eq:5.8}
\end{equation}
Put $u_i(t)=R(i,t)$ for $t>0$, and $u_i(0)=R(o)$. Lemma~\ref{stmt:5.4}, after taking suprema over $g$, gives the signed increment estimates \eqref{eq:5.6} on $t\geq s\geq T$. The values of $u_i$ on $[0,T]$ are uniformly bounded by $LT+A+V$; subdividing intervals at $T$ extends those estimates to $0\leq s\leq t$ with a common larger additive constant. Lemma~\ref{stmt:5.5} produces $2L$-bilipschitz maps $\varphi_i$ such that
\begin{equation}
\sup_{i,t}|u_i(t)-\varphi_i(t)|\leq M<\infty.\label{eq:5.9}
\end{equation}
Define
\[
K(o)=o,\qquad K(i,t)=(i,\varphi_i(t)).
\]
Formula \eqref{eq:5.1} shows that $K$ is $2L$-bilipschitz on the whole bouquet, including between distinct branches.

Choose $S\geq T$ sufficiently large that for all $g,i$ and $t\geq S$, $\alpha_g(i,t)$ lies on $\sigma(q(g))(i)$ and has radius at least $T$. Then both $K\alpha_g(i,t)$ and $P_{\sigma(q(g))}K(i,t)$ lie on this same branch, and \eqref{eq:5.8}--\eqref{eq:5.9} give
\begin{align*}
d\bigl(K\alpha_g(i,t),P_{\sigma(q(g))}K(i,t)\bigr)&\leq 2M+|R(\alpha_g(i,t))-R(i,t)|\\
&\leq 2M+D+\Delta.
\end{align*}
On the uniformly bounded region $r(x)\leq S$, the bounds on $\alpha_go$ and the common upper quasi-isometry estimate show that $r(\alpha_g x)$ is uniformly bounded. Since $K$ is bilipschitz and fixes $o$, the same comparison remains bounded there. Thus $\sup_{g,x}d(K\alpha_gx,P_{\sigma(q(g))}Kx)<\infty$; applying $K^{-1}$ proves \eqref{eq:5.7}. Equivalently, the following square commutes in \Coarse:
\[
\begin{tikzcd}[column sep=large,row sep=large]
\boldsymbol G\times\boldsymbol T_I\arrow[r,"\boldsymbol\alpha"]\arrow[d,"{\mathrm{id}_{\boldsymbol G}\times[K]}"']&\boldsymbol T_I\arrow[d,"{[K]}"]\\
\boldsymbol G\times\boldsymbol T_I\arrow[r,"{[P_{\sigma(q(-))}]}"']&\boldsymbol T_I.
\end{tikzcd}
\]
The resulting factorization of the action is represented by
\[
\begin{tikzcd}[column sep=large,row sep=large]
\boldsymbol G\times\boldsymbol T_I\arrow[rr,"\boldsymbol\alpha"]\arrow[dr,"{[q]\times\mathrm{id}_{\boldsymbol T_I}}"']&&\boldsymbol T_I\\
&(\pc(\boldsymbol G),\Emin)\times\boldsymbol T_I\arrow[ur,"{[K^{-1}P_{\sigma(-)}K]}"']&
\end{tikzcd}
\]
in \Coarse. Here the bracketed action labels denote the classes of the joint action maps. The canonical action of $\pc(\boldsymbol G)$ by branch permutations is an exact isometric action and is jointly controlled when $\pc(\boldsymbol G)$ has the minimal coarse structure. Lemma~\ref{stmt:2.8} shows that $[q]$ is a coarse homomorphism, so \eqref{eq:5.7} is precisely the claimed factorization of $\boldsymbol\alpha$ in \Coarse. Finally $K$ and $K^{-1}$ are $2L$-Lipschitz, giving the $4L^2$ bound for the realizing maps.

If $G$ is a set-group with controlled group operations, $q$ is an ordinary group homomorphism, so this factorization gives a controlled strict realization on the same bouquet.

\subsection{Classification and algebraic consequences}\label{sec:5.3}

\thm{Theorem}{stmt:5.9}{ (Classification of bouquet actions)} For $|I|\geq3$ and an arbitrary coarse group $\boldsymbol G$, the map associating the eventual branch permutation representation to an action induces a bijection
\[
\frac{\{\text{coarse actions }\boldsymbol G\curvearrowright\boldsymbol T_I\}}{\text{coarse conjugacy}}
\longleftrightarrow
\frac{\operatorname{Hom}(\pc(\boldsymbol G),\operatorname{Sym}(I))}{\operatorname{Sym}(I)}.
\]
The coarse conjugacy on the left can always be represented by a bilipschitz homeomorphism.

\proofhead An action gives $\sigma:\pc(\boldsymbol G)\to\operatorname{Sym}(I)$ by Lemma~\ref{stmt:5.2}. Every such homomorphism is realized: define
\[
\alpha_g(o)=o,\qquad \alpha_g(i,t)=(\sigma(q(g))(i),t).
\]
Because $q$ is controlled into $(\pc(\boldsymbol G),\Emin)$, nearby acting parameters yield identical permutations; each $\alpha_g$ is an isometry, so the joint action map is controlled. The group-object action identities follow exactly from the quotient group laws.

Suppose two actions with representations $\sigma,\sigma'$ are coarsely conjugate by a coarse equivalence $J$. Lemma~\ref{stmt:5.2} gives its permutation $\tau$ of the rays. To see how this interacts with the representations, fix $g\in G$ and a branch $i$, and take $x_n=(i,n)$. The sequences
\[
J\alpha_g(x_n),\qquad \alpha'_gJ(x_n)
\]
remain at uniformly bounded distance. By eventual branch preservation, the first escapes along branch $\tau\sigma(q(g))(i)$ and the second along branch $\sigma'(q(g))\tau(i)$. Sequences escaping to infinity along different branches have mutual distances tending to infinity by \eqref{eq:5.1}. Hence
\[
\tau\sigma(q(g))(i)=\sigma'(q(g))\tau(i)\qquad(g\in G,\ i\in I).
\]
Surjectivity of $q$ gives $\tau\sigma(h)=\sigma'(h)\tau$ for all $h\in\pc(\boldsymbol G)$. Thus the representations are conjugate, as expressed by
\[
\begin{tikzcd}[column sep=large,row sep=large]
\pc(\boldsymbol G)\arrow[r,"\sigma"]\arrow[d,"\mathrm{id}"']&\operatorname{Sym}(I)\arrow[d,"\operatorname{Ad}_{\tau}"]\\
\pc(\boldsymbol G)\arrow[r,"\sigma^{\prime}"']&\operatorname{Sym}(I).
\end{tikzcd}
\]

Conversely, if $\sigma'(h)=\tau\sigma(h)\tau^{-1}$ for some $\tau\in\operatorname{Sym}(I)$, the canonical permutation actions are conjugate by the isometry $P_\tau$. By Theorem~\ref{stmt:5.7}, the original actions admit respective bilipschitz changes of coordinates $K,K'$, and $(K')^{-1}P_\tau K$ represents a bilipschitz coarse conjugacy between them. This proves both the bijection and the final assertion.\qed

\thm{Corollary}{stmt:5.10}{} Let $G$ be any set-group, not necessarily finitely generated, endowed with its minimal coarse structure. Every uniform quasi-action $G\curvearrowright T_I$, $|I|\geq3$, is uniformly close to a genuine action by uniformly bilipschitz homeomorphisms fixing the common vertex. Its uniform quasi-conjugacy class is determined by the conjugacy class of the corresponding permutation representation $G\to\operatorname{Sym}(I)$, and every such representation is realized by an isometric action.
\proofhead The coarse connected components of $\boldsymbol G_{\min}$ are the individual elements, so $\pc(\boldsymbol G_{\min})$ is canonically isomorphic to $G$. The common quasi-isometry bounds, common coarse inverses and uniformly bounded composition defects make a uniform quasi-action into a coarse action $\boldsymbol G_{\min}\times\boldsymbol T_I\to\boldsymbol T_I$. Apply Theorems~\ref{stmt:5.7} and \ref{stmt:5.9}. The action obtained is an honest $G$-action because the canonical component map is the identity in this case.\qed
\thm{Corollary}{stmt:5.11}{} If $\boldsymbol G$ is coarsely connected, every coarse action of $\boldsymbol G$ on $\boldsymbol T_I$, $|I|\geq3$, is trivial in \Coarse. Equivalently, for every controlled representative $\alpha$,
\[
\sup_{g\in G,\,x\in T_I}d(\alpha_gx,x)<\infty.
\]
\proofhead The group $\pc(\boldsymbol G)$ is trivial, so Theorem~\ref{stmt:5.7} gives the trivial realization.\qed

\par\medskip

\thm{Corollary}{stmt:5.14}{} For any coarse action on $\boldsymbol T_I$ with $|I|\geq3$, the component representation $\rho_{\boldsymbol\alpha}:\pc(\boldsymbol G)\to\operatorname{Aut}_{\mathrm{Crs}}(\boldsymbol T_I)$ of \eqref{eq:2.1} has image isomorphic to $\sigma(\pc(\boldsymbol G))$ and kernel $\ker\sigma$. If $I$ is finite, the image has order at most $|I|!$.

\proofhead Theorem~\ref{stmt:5.7} conjugates $\rho_{\boldsymbol\alpha}$ by the class of a fixed bilipschitz homeomorphism to the representation by branch permutations. A nontrivial permutation of infinite rays is not close to the identity, and the conclusion follows.\qed

\par\medskip

\thm{Example}{stmt:5.16}{} Let $d(n,m)=|n-m|$ on $\mathbb Z$ and set
\[
\boldsymbol G=(\mathbb Z,\mathcal E_d)\times(\mathbb Z,\Emin),\qquad I=\mathbb Z.
\]
Both factors have exact controlled group operations; the first factor has a single coarse connected component, while every element of the second factor is a component by itself. Therefore $\pc(\boldsymbol G)\cong\mathbb Z$. On the countably infinite bouquet $T_{\mathbb Z}$ define
\[
\alpha_{(n,k)}(o)=o,\qquad \alpha_{(n,k)}(i,t)=(i+k,t).
\]

These are isometries. The resulting action is jointly controlled: the first coordinate of the acting group has no effect, and any two elements of the second factor related by an entourage are equal. The component representation is the shift $k\mapsto(i\mapsto i+k)$; its image in $\operatorname{Aut}_{\mathrm{Crs}}(\boldsymbol T_{\mathbb Z})$ is infinite, because two different shifts move points far out on an input ray into different output rays. This contrasts with the finite-image bound when $I$ is finite, without requiring any modification of the general strictification theorem.

\thm{Remark}{stmt:5.17}{} The classification concerns actions modulo coarse conjugacy. It does not say that each individual self-coarse-equivalence fixing the ends (equivalently, the branches by Example~\ref{stmt:4.13}) is close to the identity. For instance $(i,t)\mapsto(i,2t)$ on $T_I$ fixes every end but is not close to $\mathrm{id}_{T_I}$; its iterates, however, fail the uniform coarse-equivalence condition (equivalently, the common quasi-isometry bounds on this geodesic space). Similarly a bilipschitz involution interchanging the first two branches by $(1,t)\mapsto(2,2t)$ and $(2,t)\mapsto(1,t/2)$, and fixing the other branches, is not close to the canonical branch transposition, but is bilipschitz conjugate to it.

\subsection{One and two rays}\label{sec:5.4}
\thm{Theorem}{stmt:5.18}{ (Triviality on the ray)} Every coarse action of every coarse group on $[0,\infty)$ is trivial in \Coarse:
\[
\sup_{g\in G,\,t\geq0}|\alpha_g(t)-t|<\infty.
\]

\proofhead By Lemma~\ref{stmt:2.12}, the maps $\alpha_g$ have common quasi-isometry constants $L,A,R$ and uniform coarse inverses, with a common inverse-defect bound $K$ as in \eqref{eq:5.3}. Set $v_g=\alpha_{g^{-1}}(0)$. Then $\alpha_g(v_g)\leq K$, and Lemma~\ref{stmt:5.3} gives $\alpha_g(0)\leq K+B(L,A)$, so $M=\sup_g \alpha_g(0)<\infty$. Define $u(t)=\sup_g\alpha_g(t)$, finite by the bound $Lt+A+M$. The signed-increment argument of Lemma~\ref{stmt:5.4}, using Lemma~\ref{stmt:5.3} on the entire half-line and then taking suprema, gives a common $C$ with
\[
(t-s)/L-C\leq u(t)-u(s)\leq L(t-s)+C\qquad(s\leq t).
\]
As in Theorem~\ref{stmt:5.7}, \eqref{eq:5.6a} and the action defect give a common bound $D$ such that

\[
|u(\alpha_g t)-u(t)|\leq D\qquad(g,t).
\]
If $\alpha_g t\geq t$, the signed lower bound applied to $(s,t)=(t,\alpha_g t)$ implies $\alpha_g t-t\leq L(D+C)$. If $\alpha_g t\leq t$, apply the same lower bound to $(\alpha_g t,t)$ to obtain $t-\alpha_g t\leq L(D+C)$. Both cases give a uniform displacement bound.\qed

The half-line fails NE by Lemma~\ref{stmt:4.1}, yet Theorem~\ref{stmt:5.18} gives the universal coarse fixed-point property. By transport along an isomorphism in \Coarse, the triviality conclusion holds on every coarse space coarsely equivalent to the half-line.

\thm{Example}{stmt:5.19}{} The two-ray bouquet is $\mathbb R$, and the genuine isometric action of $\mathbb Z$ on $\mathbb R$ by $\alpha_n(x)=x+n$ has unbounded orbits. When $\mathbb Z$ carries its standard metric coarse structure, this is a jointly controlled coarse action, since the group is abelian and its multiplication is controlled. Hence the conclusions for one ray and at least three rays do not extend to two rays.

\subsection{Coarsely equivalent models and limits of rigidity}\label{sec:5.5}

\thm{Corollary}{stmt:5.20}{} Let $\boldsymbol X$ be an arbitrary coarse space coarsely equivalent to $\boldsymbol T_I$, $|I|\geq3$, and let a coarse group $\boldsymbol G$ act on $\boldsymbol X$ in \Coarse. Then the action is coarsely conjugate to the pullback along $[q]:\boldsymbol G\to(\pc(\boldsymbol G),\Emin)$ of the canonical isometric action of $\pc(\boldsymbol G)$ on $T_I$ associated with a homomorphism $\sigma:\pc(\boldsymbol G)\to\operatorname{Sym}(I)$. The induced homomorphism $\rho_{\boldsymbol\alpha}:\pc(\boldsymbol G)\to\operatorname{Aut}_{\mathrm{Crs}}(\boldsymbol X)$ has kernel $\ker\sigma$. In particular, the coarse conjugacy classes of actions of $\boldsymbol G$ on $\boldsymbol X$ are classified by the same conjugacy classes of permutation representations as in Theorem~\ref{stmt:5.9}.

\proofhead Transport the action along a coarse equivalence $u:X\to T_I$ with coarse inverse $v$, using representatives $\widetilde{\alpha}_g=u\alpha_gv$:
\[
\begin{tikzcd}[column sep=large,row sep=large]
\boldsymbol G\times\boldsymbol X\arrow[r,"\boldsymbol\alpha"]\arrow[d,"{\mathrm{id}_{\boldsymbol G}\times[u]}"']&\boldsymbol X\arrow[d,"{[u]}"]\\
\boldsymbol G\times\boldsymbol T_I\arrow[r,"\widetilde{\boldsymbol\alpha}"']&\boldsymbol T_I.
\end{tikzcd}
\]
This is a commutative square in \Coarse. Theorem~\ref{stmt:5.7} applied to $\widetilde{\boldsymbol\alpha}$ gives the desired conjugacy via $[K\circ u]$. The component representation is conjugated by the same isomorphism, so Corollary~\ref{stmt:5.14} gives the kernel statement. Theorem~\ref{stmt:5.9} gives the classification, since transport along $[u]$ and its inverse induces inverse bijections of conjugacy classes. If $X$ is geodesic metric, $K\circ u$ is a quasi-isometry.\qed

\thm{Example}{stmt:5.21}{} Glue three Euclidean planes at their origins with the intrinsic path metric. The resulting proper geodesic space $X$ (with induced coarse space $\boldsymbol X$) has three ends, and the joining point is a compact three-way separator. Nevertheless, irrational rotation of one plane, acting identically on the other two, is an isometry fixing all three ends. Distinct powers give distinct classes in $\operatorname{Aut}_{\mathrm{Crs}}(\boldsymbol X)$, since the displacement between two different rotations is unbounded. The resulting isometric action of $\mathbb Z$ with the minimal coarse structure and the trivial action have the same end representation but cannot be coarsely conjugate: their component representations have different kernels. Thus, for a general three-ended space, the induced action on the ends does not classify its coarse action. The bouquet theorem uses the one-dimensional rigidity of each branch, not merely the number of ends.

\begin{samepage}
\begin{acknowledgements}
I am grateful to Andronick Arutyunov for drawing my attention to questions concerning coarse fixed points. I am also deeply indebted to Alexey Naianzin for his careful reading of earlier versions of the manuscript. I would further like to thank Vladimir Manuilov and Andrey Ryabichev, who served as reviewers of my master's thesis, one chapter of which contained preliminary versions of the results presented in this paper.
\end{acknowledgements}
\end{samepage}


\begin{thebibliography}{99}
\setlength{\itemsep}{3pt}
\setlength{\parsep}{0pt}
\setlength{\parskip}{0pt}
\raggedright

\bibitem{LeitnerVigolo2023}
A. Leitner and F. Vigolo, \emph{An Invitation to Coarse Groups}, Lecture Notes in Mathematics, vol.~2339, Springer, Cham, 2023. Numbered references in this article follow \href{https://arxiv.org/abs/2203.08591v3}{arXiv:2203.08591v3}.

\bibitem{Manning2006}
J. F. Manning, \emph{Quasi-actions on trees and property (QFA)}, J. London Math. Soc. (2) \textbf{73} (2006), 84--108.

\bibitem{MosherSageevWhyte2003}
L. Mosher, M. Sageev and K. Whyte, \emph{Quasi-actions on trees I. Bounded valence}, Ann. of Math. (2) \textbf{158} (2003), 115--164.

\bibitem{BrodskiyDydakMitra2008}
N. Brodskiy, J. Dydak and A. Mitra, \emph{Coarse structures and group actions}, Colloq. Math. \textbf{111} (2008), 149--158.

\bibitem{BunkeEngel2020}
U. Bunke and A. Engel, \emph{Homotopy Theory with Bornological Coarse Spaces}, Lecture Notes in Mathematics, vol.~2269, Springer, Cham, 2020.

\bibitem{DikranjanZava2017}
D. Dikranjan and N. Zava, \emph{Some categorical aspects of coarse spaces and balleans}, Topology Appl. \textbf{225} (2017), 164--194.

\bibitem{DydakHoffland2008}
J. Dydak and C. S. Hoffland, \emph{An alternative definition of coarse structures}, Topology Appl. \textbf{155} (2008), 1013--1021.

\bibitem{Sankaran2006}
P. Sankaran, \emph{On homeomorphisms and quasi-isometries of the real line}, Proc. Amer. Math. Soc. \textbf{134} (2006), 1875--1880. See also \href{https://arxiv.org/abs/math/0606385}{arXiv:math/0606385}.

\bibitem{Fukaya2011}
T. Fukaya, \emph{Coarse dynamics and fixed-point theorem}, Nagoya Math. J. \textbf{202} (2011), 1--13.

\bibitem{TesseraWinkel2022}
R. Tessera and J. Winkel, \emph{Coarse fixed point properties}, preprint, \href{https://arxiv.org/abs/2212.04900}{arXiv:2212.04900}, 2022.

\bibitem{Geoghegan2008}
R. Geoghegan, \emph{Topological Methods in Group Theory}, Graduate Texts in Mathematics, vol.~243, Springer, New York, 2008.

\bibitem{Hartmann2020}
E. Hartmann, \emph{Coarse compactifications of proper metric spaces}, preprint, \href{https://arxiv.org/abs/2009.08147}{arXiv:2009.08147}, 2020.

\bibitem{Rashed2022}
H. S. Rashed, \emph{A Coarse Approach to the Freudenthal Compactification and Ends of Groups}, Ph.D. thesis, University of Tennessee, Knoxville, 2022.

\bibitem{BenjaminiSchrammTimar2012}
I. Benjamini, O. Schramm and \'A. Tim\'ar, \emph{On the separation profile of infinite graphs}, Groups Geom. Dyn. \textbf{6} (2012), 639--658.

\bibitem{Roe2003}
J. Roe, \emph{Lectures on Coarse Geometry}, University Lecture Series, vol.~31, American Mathematical Society, Providence, RI, 2003.

\bibitem{Roe1993}
J. Roe, \emph{Coarse Cohomology and Index Theory on Complete Riemannian Manifolds}, Mem. Amer. Math. Soc. \textbf{104} (1993), no.~497.

\bibitem{GuilbaultMoran2023}
C. R. Guilbault and M. A. Moran, \emph{Coarse $\mathcal Z$-boundaries for groups}, Michigan Math. J. \textbf{73} (2023), 693--718.

\bibitem{BorceuxJanelidzeKelly2005}
F. Borceux, G. Janelidze and G. M. Kelly, \emph{Internal object actions}, Comment. Math. Univ. Carolin. \textbf{46} (2005), 235--255.

\bibitem{MacLaneMoerdijk1992}
S. Mac Lane and I. Moerdijk, \emph{Sheaves in Geometry and Logic: A First Introduction to Topos Theory}, Universitext, Springer, New York, 1992.

\bibitem{BridsonHaefliger1999}
M. R. Bridson and A. Haefliger, \emph{Metric Spaces of Non-Positive Curvature}, Grundlehren der mathematischen Wissenschaften, vol.~319, Springer, Berlin, 1999.

\bibitem{Cameron2004}
P. J. Cameron, \emph{Automorphisms of graphs}, in Topics in Algebraic Graph Theory (L. W. Beineke and R. J. Wilson, eds.), Cambridge University Press, Cambridge, 2004, 137--155.

\bibitem{Jung1981}
H. A. Jung, \emph{A note on fragments of infinite graphs}, Combinatorica \textbf{1} (1981), 285--288.

\end{thebibliography}
\end{document}